\documentclass[12pt]{article}

\usepackage[utf8]{inputenc}
\usepackage[a4paper,nomarginpar]{geometry}
\usepackage[english]{babel}
\usepackage{enumitem}
\usepackage{amsmath,amsfonts,amssymb,amsthm,amscd}
\usepackage{tikz,xcolor}
\usepackage{mathrsfs}
\allowdisplaybreaks

\theoremstyle{plain}
\newtheorem{theorem}{Theorem}
\newtheorem{lemma}[theorem]{Lemma}
\newtheorem{corollary}[theorem]{Corollary}

\theoremstyle{definition}
\newtheorem{definition}[theorem]{Definition}
\newtheorem{remark}[theorem]{Remark}
\newtheorem{example}[theorem]{Example}

\newcommand{\N}{\mathbb{N}} 
\newcommand{\Z}{\mathbb{Z}} 
\newcommand{\R}{\mathbb{R}} 
\newcommand{\K}{\mathbb{K}} 

\newcommand{\cP}{\mathcal{P}}

\newcommand{\card}{\operatorname{card}}

\newcommand{\eps}{\varepsilon}

\title{Chain recurrence for weighted composition operators}

\author{Jo\~ao V. A. Pinto}

\date{}

\begin{document}
	
	\maketitle
	
	\begin{abstract}	
In this paper, we characterize the dynamical property of chain recurrence for weighted composition operators acting on spaces of the form $C_0(\Omega)$, $C_b(\Omega)$, and $L^p(\mu)$ for $p\in[1,\infty)$. As corollaries, we obtain characterizations in the setting of weighted translation operators on the spaces $C_0(\R)$, $C_b(\R)$, and $L^p(\R)$ for $p\in[1,\infty)$.
	\end{abstract}
	
	\section{Introduction}
    In \cite{Conley1988}, Conley introduced the notion of chain recurrence, which is the main dynamical property investigated in the present work. In essence, chain recurrence captures the idea that a point can return to itself through arbitrarily accurate pseudo-orbits, even when its actual orbit does not return arbitrarily close to it. Below, we recall the corresponding formal definition in the setting of metric spaces.
    \begin{definition}\label{defchain}
        Let $(X,d)$ be a metric space and let $f:X\to X$ be a continuous map. Given $\delta>0$ and $x,y\in X$, a finite sequence $x=x_0,x_1,\ldots,x_n=y$, with $n\geq1$, is called a $\delta$-chain for $f$ from $x$ to $y$ if
$$d(f(x_i),x_{i+1})<\delta\quad\text{for all }i\in\{0,\ldots,n-1\}.$$
A point $x\in X$ is said to be {\it chain recurrent} for $f$ if, for every $\delta>0$, there exists a $\delta$-chain for $f$ from $x$ to itself. We say that $f$ is {\it chain recurrent} if every point of $X$ is chain recurrent for $f$.
    \end{definition}
    We will study this property in the context of weighted composition operators. Let $X$ be a space of functions. A weighted composition operator is an operator $C_{w,f}:X\to X$ of the form
$$
C_{w,f}(\varphi) = (\varphi \circ f) w \quad \text{for every } \varphi \in X,
$$
where $f$ (called the {\it composition function}) and $w$ (called the {\it weight function}) are suitably chosen functions. This class of operators is one of the most important in linear dynamics, which is a branch of the theory of dynamical systems devoted to the study of dynamical properties of linear operators acting on topological vector spaces. Weighted composition operators provide a major source of examples and counterexamples and are particularly useful for distinguishing between different dynamical properties within the framework of linear dynamics.
    
    As a notable example, we mention the classical work \cite{BerMe}, in which the authors solved a problem that had remained open for more than 50 years by showing that the converse of the following implication
$$T\text{ is an invertible hyperbolic operator on a Banach space }X \Longrightarrow T\text{ is structurally stable},$$
established in \cite{Palis1968}, is false. To this end, the authors constructed a class of invertible weighted backward shifts, which belong to the class of weighted composition operators, that are structurally stable but not hyperbolic.

There is a vast literature characterizing various dynamical properties of such operators in several settings. In the differentiable context, we refer, for instance, to \cite{AJK, KalSan22}. In the measure-theoretic setting, we mention the works \cite{BerBonPin26, Nilson2, DAnDarMai21, DarPi}. Finally, in the context of spaces of continuous functions, we refer to \cite{BerBonPin26, Nilson12, Nilson2, Pinto2}. In \cite{Pinto2}, the author characterizes the shadowing property for weighted composition operators acting on a general class of spaces of continuous functions, among them, the spaces $C_0(\Omega)$ and $C_b(\Omega)$. These characterizations motivated the present work. In Sections~3 and~4 of the first version of this paper, we used some of the techniques and hypotheses from \cite{Pinto2} to characterize chain recurrence for weighted composition operators acting on the spaces $C_0(\Omega)$ and $C_b(\Omega)$, respectively. During the revision of the manuscript, ChatGPT (OpenAI) pointed out that these additional hypotheses were unnecessary and suggested some modifications to one of the parts of the proofs of these characterizations. We therefore removed the additional hypotheses and incorporated the suggested modifications into the proofs.

In \cite{DAnDarMai21}, the authors characterize the shadowing property for composition operators acting on the spaces $L^p(\mu)$ for $p\in[1,\infty)$ under the assumptions of dissipativity and bounded distortion. This result was subsequently extended to weighted composition operators in \cite{Nilson12}. These works are relevant to the present article, since in Section 5 we will provide characterizations of chain recurrence for weighted composition operators acting on the spaces $L^p(\mu)$ for $p\in[1,\infty)$. In one of these characterizations, we will make use of the assumptions of dissipativity and bounded distortion, as well as a technique involving a semiconjugacy with a weighted shift, employed in the aforementioned works.

A fundamental ingredient in the present work is \cite[Theorem~22]{ABM}. This result characterizes the chain recurrence property for weighted backward shifts on the spaces $\ell^p(\Z)$, for $p\in[1,\infty)$, and $c_0(\Z)$. The argument used to prove this result served as a source of inspiration for the proofs of several of our characterizations. For instance, the proofs of the main results in Sections~3 and~4 can be viewed as generalizations of that argument. In Section~5, we use \cite[Theorem~22]{ABM} directly to prove the necessity part of Theorem~\ref{TeoLpcond}.

As an application, we obtain characterizations of chain recurrence for weighted translation operators acting on the spaces $C_0(\R)$, $C_b(\R)$, and $L^p(\R)$ for $p\in[1,\infty)$. To illustrate the use of these characterizations, we distinguish, in the context of weighted translations, chain recurrence from distributional chaos, the shadowing property, and mean Li--Yorke chaos in Sections 3, 4, and 5, respectively. Another application is Corollary \ref{colinfty}, presented in Section~4, which characterizes the chain recurrence property for weighted backward shifts on the space $\ell^\infty(\Z)$. In summary, the paper is organized as follows:
\begin{itemize}
    \item \textbf{Section 2:} We present all the necessary definitions, results, and notation.
    \item \textbf{Section 3:} We characterize the chain recurrence property for weighted composition operators acting on spaces of the form $C_0(\Omega)$. To illustrate the use of our theorems, we use the characterization obtained for weighted translation operators acting on $C_0(\R)$ to distinguish the properties of chain recurrence and distributional chaos in this context.
    \item \textbf{Section 4:} We characterize the chain recurrence property for weighted composition operators acting on spaces of the form $C_b(\Omega)$. As a first application, we characterize chain recurrence for weighted backward shifts on $\ell^{\infty}(\Z)$. To illustrate the use of our theorems, we apply the characterizations obtained for weighted translation operators acting on $C_b(\R)$ to distinguish between chain recurrence and shadowing in this context.
    \item \textbf{Section 5:} We present results characterizing chain recurrence for weighted composition operators acting on spaces of the form $L^p(\mu)$ for $p\in[1,\infty)$. We first establish a sufficient condition and then obtain a necessary and sufficient condition under the additional hypotheses of dissipativity and bounded distortion. To illustrate the use of our theorems, we apply the characterizations obtained for weighted translation operators acting on $L^p(\R)$ to distinguish between chain recurrence and mean Li--Yorke chaos in this context.
\end{itemize}
 
	\section{Preliminaries}
    Throughout this text, $\mathbb{K}$ denotes either the field $\mathbb{R}$ of real numbers or the field $\mathbb{C}$ of complex numbers, $\mathbb{Z}$ denotes the ring of integers, $\mathbb{N}$ denotes the set of all positive integers, and $\mathbb{N}_0 = \mathbb{N} \cup \{0\}$. In this work, the symbol $\bigsqcup$ will be used to denote a disjoint union. By an ({\it invertible}) {\em operator} on a Banach space $Y$, we mean a continuous (invertible) linear map $T : Y \to Y$. Finally, we adopt the usual conventions that empty sums are 0 and the supremum over the empty set is equal to zero. Next, we present the concepts and results that will be used throughout this work.
    
    \subsection{Chain recurrence}
The main notion of this work, namely, chain recurrence, was introduced in Definition \ref{defchain}. A closely related notion is that of chain transitivity, which we define below. 
\begin{definition}
Let $X$ be a metric space and $f:X\to X$ be a continuous map. We say that $f$ is {\it chain transitive} if, for every $\varepsilon>0$ and every $x,y\in X$, there exists an $\varepsilon$-chain for $f$ from $x$ to $y$.
\end{definition}
It is well known that, in the linear setting, that is, when considering an operator $T$ on a Banach space $X$, the notions of chain recurrence and chain transitivity coincide. Therefore, in some parts of this work, we will make use of the definition of chain transitivity rather than that of chain recurrence. Another well-known result is that chain recurrence is preserved under uniformly continuous semiconjugacies. This fact is established in the following lemma.
    \begin{lemma}\label{LCR1}
        Let $X$ and $Y$ be metric spaces, let $T:X\to X$ and $S:Y\to Y$ be continuous maps, and let $\pi:X\to Y$ be a surjective uniformly continuous map such that $\pi\circ T=S\circ\pi.$ Therefore, if $T$ is chain recurrent, then $S$ is chain recurrent.
    \end{lemma}
     \begin{definition}
    A Banach (resp., Fr\'echet) space $X$ which is a vector subspace of the product space $\mathbb{K}^{\mathbb{Z}}$ is a \emph{Banach sequence space} (resp., \emph{Fr\'echet sequence space}) over $\Z$ if the inclusion map $X \to \mathbb{K}^{\mathbb{Z}}$ is continuous, i.e., convergence in $X$ implies coordinatewise convergence.
\end{definition}

Let $X$ be a Banach (resp., Fr\'echet) sequence space over $\Z$. If $w := (w_n)_{n\in\mathbb{Z}}$ is a sequence of nonzero scalars, the Closed Graph Theorem implies that the \emph{weighted backward shift} $B_w$ defined by
\[
B_w((x_n)_{n\in\mathbb{Z}}) := (w_n x_{n+1})_{n\in\mathbb{Z}}
\]
is an operator on $X$ provided that it maps $X$ into itself. As usual, we denote by $(e_n)_{n\in\Z}$ the sequence of canonical vectors, where $e_n := (\delta_{n,j})_{j\in\mathbb{Z}} \in \mathbb{K}^{\mathbb{Z}}$ for $n\in\Z$. We now present some examples of classical Banach sequence spaces over $\Z$.
    \begin{example}
\begin{itemize}
    \item[(a)] The classical Banach spaces
    $$\ell^p(\Z):=\left\{x=(x_n)_{n\in\Z}\in\K^{\Z}:\sum_{n\in\Z}|x_n|^p<\infty\right\}\quad \text{for }p\in[1,\infty),$$
    and
    $$c_0(\Z):=\left\{x=(x_n)_{n\in\Z}\in\K^{\Z}:\lim_{|n|\to\infty}x_n=0\right\},$$
    endowed with their usual norms
    $$\|x\|_p:=\left(\sum_{n\in\Z}|x_n|^p\right)^{1/p}\quad\text{and}\quad\|x\|_\infty:=\sup_{n\in\Z}|x_n|,$$
    respectively, are Banach sequence spaces over $\Z$ in which the canonical vectors $(e_n)_{n\in\Z}$ form a Schauder basis.
    \item[(b)] The classical Banach space
    $$\ell^\infty(\Z):=\left\{x=(x_n)_{n\in\Z}\in\K^{\Z}:\sup_{n\in\Z}|x_n|<\infty\right\},$$
    endowed with its usual norm
    $$\|x\|_\infty:=\sup_{n\in\Z}|x_n|,$$
    is a Banach sequence space over $\Z$ in which the canonical vectors $(e_n)_{n\in\Z}$ do not form a Schauder basis.
\end{itemize}
\end{example}
As mentioned in the introduction, \cite[Theorem 22]{ABM} characterizes chain recurrence for weighted backward shifts on the spaces $\ell^p(\Z)$ for $p\in[1,\infty)$ and $c_0(\Z)$. We emphasize that \cite[Theorem 14]{BerPer} generalizes this result to the setting of Fréchet sequence spaces in which the canonical vectors $(e_n)_{n\in\Z}$ form a Schauder basis. Below, we state \cite[Theorem 22]{ABM}.
    \begin{lemma}[{\cite[Theorem 22]{ABM}}]\label{LCR2}
        Suppose that $X:=\ell^p(\Z)$ for $p\in[1,\infty)$ or $X:=c_0(\Z)$. Suppose that the bilateral weighted backward shift $B_w$, with nonzero weights $w := (w_n)_{n \in \mathbb{Z}}$, is an invertible operator on $X$.  Then $B_w$ is chain recurrent if and only if
\[
\sum_{n=1}^{\infty}\frac{1}{|w_{-n}\cdots w_{-1}|}
=\infty\quad\text{and}\quad
\sum_{n=1}^{\infty}|w_0\cdots w_{n-1}|
=
\infty.
\]
    \end{lemma}
    \subsection{Weighted composition operators on $C_0(\Omega)$ and $C_b(\Omega)$}
    Let $\Omega$ be a topological space. We denote by $C_b(\Omega)$ the Banach space over $\mathbb{K}$ 
of all bounded continuous maps $\varphi : \Omega \to \mathbb{K}$ endowed with the supremum norm
$$ \|\varphi\|_{\infty} := \sup_{x \in \Omega} |\varphi(x)|.$$
We denote by $C_0(\Omega)$ the space of all continuous maps $\varphi : \Omega \to \mathbb{K}$ that vanish at infinity. Note that $C_0(\Omega)$ is a closed subspace of $C_b(\Omega)$. Given any bounded map $\varphi : \Omega \to \mathbb{K}$ and any $B \subset \Omega$, 
we define
\[
\|\varphi\|_{\infty,\,B} := \sup_{x \in B} |\varphi(x)|.
\]
In the case $B = \Omega$, we usually write $\|\varphi\|_{\infty}$ instead of $\|\varphi\|_{\infty,\,\Omega}$. Recall that the \emph{support} of $\varphi : \Omega \to \mathbb{K}$ is defined by
\[
\operatorname{supp}\varphi :=\overline{ \{x \in \Omega : \varphi(x) \neq 0\}}.
\]
We also consider the space $C_c(\Omega)$, which is the subspace of $C_0(\Omega)$ consisting of those $\varphi \in C_0(\Omega)$
that have compact support. Note that $\overline{C_c(\Omega)}=C_0(\Omega)$. 
\begin{definition}\label{DefIS}
        We say that the triple $(\Omega,f,w)$ is an {\it invertible system} if the following conditions hold:
        \begin{enumerate}
            \item[(C1)] $\Omega$ is a locally compact Hausdorff space;
            \item[(C2)] $w: \Omega \to \K$ is a continuous function such that $0 < \inf_{x \in \Omega} |w(x)| \le \sup_{x \in \Omega}|w(x)|< \infty$;
            \item[(C3)] $f: \Omega \to \Omega$ is a homeomorphism.
        \end{enumerate}
    \end{definition}

Let $(\Omega,f,w)$ be an invertible system and consider $X:=C_0(\Omega)$ or $X:=C_b(\Omega)$. It is a simple exercise to verify that the weighted composition operator
\[
C_{w,f}:X\to X,\qquad\text{given by } C_{w,f}(\varphi)=(\varphi\circ f)w
\]
 for $\varphi\in X$, is an invertible operator. In the same context, to simplify notation, we define the following sequence of functions $(w^{[n]})_{n\in \Z}$, where 
   \begin{equation}\label{seoffun}
       \begin{cases}
  w^{[0]}:=1, w^{[1]}:=w, w^{[-1]}:=\frac{1}{w\circ f^{-1}};  \\
w^{[n]}:=(w\circ f^{n-1})w^{[n-1]}, \quad \text{for } n\ge 2;  \\
w^{[-n]}:=\frac{1}{w\circ f^{-n}}w^{[-(n-1)]}, \quad \text{for } n\ge 2.
\end{cases}
   \end{equation}
   It is easy to see that $(C_{w,f})^n(\varphi)=(\varphi\circ f^n)w^{[n]}$ for all $n\in \Z$, and for all $\varphi\in X$.
   \begin{example}\label{exc0cb}
      If $\Omega = \Z$ endowed with the discrete topology and $f : n \in \Z \mapsto n+1 \in \Z$, 
then $C_0(\Omega) = c_0(\Z)$ and $C_b(\Omega) = \ell^{\infty}(\Z)$, 
and $C_{w,f}$ coincides with the weighted backward shift $B_w$.
   \end{example}
   \begin{example}\label{ExPC1}
       If $\Omega = \R$ endowed with its usual topology and $f : x \in \R \mapsto x+1 \in \R$, 
then $C_0(\Omega) = C_0(\R)$ and $C_b(\Omega) = C_b(\R)$
and $C_{w,f}$ coincides with the {\em weighted translation operator}
\[
T_w : \varphi \in X \mapsto \varphi(\cdot + 1) w(\cdot) \in X,
\]
where $X:=C_0(\R)$ or $X:=C_b(\R)$. When $w\equiv 1$, we denote $T_w$ by $\mathcal{T}$ and we simply call it a {\it translation operator}.
   \end{example}
   
    \subsection{Weighted composition operators on $L^p(\mu)$}
Throughout this article, we fix $p\in [1,\infty)$. Let $(X,\mathcal{B},\mu)$ be a positive measure space. We denote by $L^p(\mu)$ the Banach space over $\K$ of all $\K$-valued $p$-integrable functions on $(X,\mathcal{B},\mu)$ endowed with the $p$-norm
\[
\|\varphi\|_p := \Big(\int_X |\varphi|^p d\mu\Big)^{\frac{1}{p}} \quad \text{for }\varphi \in L^p(\mu).
\]
We denote by $\mathcal{B}^{+}_{\operatorname{fin}}$ the set of all $A\in \mathcal{B}$ with $0<\mu(A)<\infty$. 
\begin{definition}\label{def1PL}
		We say that $(X, \mathcal{B}, \mu, f,w)$ is an {\it admissible measurable system} if the following conditions hold:
		\begin{enumerate}
			\item[(M1)] $(X, \mathcal{B}, \mu)$ is a positive measure space;
			\item[(M2)] $f : X \to X$ is a bijective bimeasurable transformation, i.e., $f(B) \in \mathcal{B}$ and $f^{-1}(B) \in \mathcal{B}$ for every $B \in \mathcal{B}$, and $w: X \to \mathbb{K}\setminus \{0\}$ is a measurable function;
			\item[(M3)] There is $C > 0$ such that  
			$$\int_B |w|^p d\mu \le C \, \mu(f(B))  \quad \text{for every } B \in \mathcal{B} $$
			and
			$$\int_B \frac{1}{|w\circ f^{-1}|^p} d\mu \le C \, \mu(f^{-1}(B)) \quad \text{for every } B \in \mathcal{B}.$$
		\end{enumerate}
	\end{definition}
In Definition \ref{def1PL}, under the first two conditions, simple calculations show that the third condition ensures the invertibility of the weighted composition operator $C_{w,f}:L^p(\mu)\to L^p(\mu)$. To simplify the notation, we introduce the following definition.
\begin{definition}
    Let $(X, \mathcal{B}, \mu, f,w)$ be an admissible measurable system. We define the following sequence of measures $(\mu_n)_{n\in \Z}$ given by 
		$$\mu_n(B)=\int_{B}^{}|w^{[n]}|^p d\mu \quad \text{for all } B \in \mathcal{B}\text{ and }n\in\Z,$$
        where the functions $(w^{[n]})_{n\in\Z}$ come from \eqref{seoffun}.
\end{definition}
\begin{example}
       If $X = \Z$, $\mathcal{B} = \cP(\Z)$ (the power set of $\Z$), $\mu$ is the counting measure on $\mathcal{B}$ 
and $f : n \in \Z \mapsto n+1 \in \Z$, then $L^p(\mu) = \ell^p(\Z)$
and $C_{w,f}$ coincides with the weighted backward shift $B_w$ on $\ell^p(\Z)$.
   \end{example}
   \begin{example}\label{exLPT}
       If $X = \R$, $\mathcal{B}$ is the usual Borel $\sigma$-algebra on $\R$, generated by the intervals, 
$\mu$ is the Lebesgue measure on $\mathcal{B}$ and $f : x \in \R \mapsto x+1 \in \R$, then 
$L^p(\mu) = L^p(\R)$ and $C_{w,f}$ coincides with the {\em weighted translation operator}
\[
T_w : \varphi \in L^p(\R) \mapsto \varphi(\cdot + 1) w(\cdot) \in L^p(\R).
\]
When $w\equiv 1$, we denote $T_w$ by $\mathcal{T}$ and we simply call it a {\it translation operator}.
   \end{example}
    
    \section{The case of the space $C_0(\Omega)$}
To prove the main result of this section, we will need the following simple lemma.
\begin{lemma}\label{LC}
    Let $(\Omega,f,w)$ be an invertible system. Suppose that, for every $x\in \Omega$, 
   $$\sum_{n=1}^{\infty}\left|w^{[-n]}(x)\right|=\infty\quad\text{and}\quad\sum_{n=1}^{\infty}\left|w^{[n]}(x)\right|=\infty.$$
    Then, for each compact set $K\subset \Omega$ and $C>0$, there exists $M\in\N$ such that 
    $$\sum_{n=1}^{M}\left|w^{[-n]}(x)\right|>C\quad\text{and}\quad\sum_{n=1}^{M}\left|w^{[n]}(x)\right|>C\quad \text{for every }x\in K.$$
\end{lemma}
\begin{proof}
Fix a nonempty compact set $K\subset \Omega$ and $C>0$. For each $x\in K$, by hypothesis, there exists $M_x\in\N$ such that 
\begin{equation}\label{eqL11}
    \sum_{n=1}^{M_x}\left|w^{[-n]}(x)\right|>C+1\quad\text{and}\quad\sum_{n=1}^{M_x}\left|w^{[n]}(x)\right|>C+1.
\end{equation}
By the continuity of the functions $w^{[\pm 1]},\cdots , w^{[\pm M_x]}$, there exists a neighborhood $V_x$ of $x$ such that, for every $y\in V_x$, we have 
\begin{equation}\label{eqL12}
    \left| w^{[i]}(x)-w^{[i]}(y) \right|<\frac{1}{2M_x}\quad\text{for all }i=\pm 1,\cdots, \pm M_x.
\end{equation}
By \eqref{eqL11} and \eqref{eqL12}, we obtain, for each $y\in V_x$, 
\begin{equation}\label{eqL13}
    \begin{cases}
\sum_{n=1}^{M_x}\left|w^{[n]}(y)\right|>\sum_{n=1}^{M_x}\left(\left|w^{[n]}(x)\right|-\frac{1}{2M_x}\right)>C, & \text{and}\\
\sum_{n=1}^{M_x}\left|w^{[-n]}(y)\right|>\sum_{n=1}^{M_x}\left(\left|w^{[-n]}(x)\right|-\frac{1}{2M_x}\right)>C.
\end{cases}
\end{equation}
Since $K$ is compact, there exist $m\in\N$ and $x_1,\cdots, x_m\in K$ such that $K\subset \bigcup_{j=1}^{m}V_{x_j}$. Define $M:=\max \{M_{x_j}:j=1,\cdots, m\}$. Take $x\in K$. Thus, there is $j\in \{1,\cdots, m\}$ such that $x\in V_{x_j}$. Therefore, by \eqref{eqL13}, we obtain
$$\sum_{n=1}^{M}\left|w^{[n]}(x)\right|\ge\sum_{n=1}^{M_{x_j}}\left|w^{[n]}(x)\right|>C,\quad \text{and}\quad\sum_{n=1}^{M}\left|w^{[-n]}(x)\right|\ge\sum_{n=1}^{M_{x_j}}\left|w^{[-n]}(x)\right|>C.$$
This completes the proof.
\end{proof}
\begin{theorem}\label{teosufc0}
    Let $(\Omega,f,w)$ be an invertible system. Then the weighted composition operator $C_{w,f}$ on the space $C_0(\Omega)$ is chain recurrent if and only if
    \begin{equation}\label{eqMT1}
\sum_{n=1}^{\infty}\left|w^{[-n]}(x)\right|=\infty\quad\text{and}\quad\sum_{n=1}^{\infty}\left|w^{[n]}(x)\right|=\infty \quad \text{for every }x\in \Omega.
    \end{equation}
\end{theorem}
\begin{proof}
($\Rightarrow$): Suppose that $C_{w,f}$ is chain recurrent. Fix $x\in \Omega$ and $L>0$. Since $\Omega$ is a locally compact Hausdorff space, there exists a function $\varphi \in C_0(\Omega)$ such that $\varphi(x)=L$. Since $C_{w,f}$ is chain recurrent, there exists a 1-chain for $C_{w,f}$ from $\varphi_0:=0$ to $\varphi$, say 
    $$\varphi_0=0,\varphi_1,\cdots, \varphi_k,\varphi_{k+1}:= \varphi\quad \text{for some }k\in \N.$$
    Thus, for each $j\in \{0,\cdots, k\}$ there exists $\psi^{(j)}\in C_0(\Omega)$ such that 
    $$\varphi_{j+1}=C_{w,f}(\varphi_{j})+\psi^{(j)}\quad \text{and}\quad \left\|\psi^{(j)}  \right\|_{\infty}<1.$$
    Then we can write $\varphi=\varphi_{k+1}=\sum_{j=0}^{k}C_{w,f}^{k-j}(\psi^{(j)})$. Hence,  
    $$L=\left| \psi^{(k)}(x)+\sum_{j=0}^{k-1}w^{[k-j]}(x) \psi^{(j)}(f^{k-j}(x)) \right|\le 1+\sum_{j=0}^{k-1}|w^{[k-j]}(x)|.$$
    Since $L>0$ is arbitrary, we obtain $\sum_{j=1}^{\infty}\left| w^{[j]}(x) \right|=\infty.$ Since $C_{w,f}$ is chain recurrent, so is $C_{w,f}^{-1}$. Applying the same argument as above with $C_{w,f}^{-1}$ in place of $C_{w,f}$, we obtain $\sum_{j=1}^{\infty}\left|w^{[-j]}(x)\right|=\infty.$

   ($\Leftarrow$): Fix $\eps>0$. We divide our argument into two parts:
        \begin{itemize}
            \item \underline{\text{Step 1:}} In this part, we prove that, for all $\varphi\in C_0(\Omega)$, there is an $\varepsilon$-chain for $C_{w,f}$ from 0 to $\varphi$. Fix $\varphi\in C_0(\Omega)$. Since $\overline{C_c(\Omega)}=C_0(\Omega)$, there exists $\psi \in C_c(\Omega)$ such that 
            \begin{equation}\label{eqT11}
                \left\| \varphi- \psi \right\|_{\infty}<\eps.
            \end{equation}
            Denote $K:=\text{supp}(\psi)$. By \eqref{eqMT1} and Lemma \ref{LC}, there exists $M\in \N$ with $\sum_{n=1}^{M}\left|w^{[n]}(x)\right|>\frac{2(\left\| \psi \right\|_{\infty}+1)}{\varepsilon}$ for every $x\in K$. Then
            \begin{equation}\label{eqT12}
                \left\| \frac{1}{\sum_{n=1}^{M}\left|w^{[n]}\right|} \right\|_{\infty,\, K}\le \frac{\eps}{2(\left\| \psi \right\|_\infty+1)}.
            \end{equation}
            Define $\varphi_0:=0$. Now, suppose that $\varphi_0,\ldots,\varphi_{j-1}$ have been defined for some $j\in\{1,\ldots,M\}$. Define 
            $$\varphi_j:=C_{w,f}(\varphi_{j-1})+\frac{(e_j\psi)\circ f^{-M+j-1}}{\left(\sum_{k=1}^{M}|w^{[k]}|\right)\circ f^{-M+j-1}},$$
            where $e_{j}:\Omega\to \K$ satisfies $e_jw^{[M-j+1]}=\left| w^{[M-j+1]} \right|$. By \eqref{eqT12}, we have
            \begin{equation}
                \begin{aligned}
\label{eqT13}\left\| C_{w,f}(\varphi_{j-1})-\varphi_j \right\|_{\infty}&= \left\|  \frac{(e_j\psi)\circ f^{-M+j-1}}{\left(\sum_{k=1}^{M}|w^{[k]}|\right)\circ f^{-M+j-1}} \right\|_{\infty}\\
&=\left\|  \frac{\psi\circ f^{-M+j-1}}{\left(\sum_{k=1}^{M}|w^{[k]}|\right)\circ f^{-M+j-1}} \right\|_{\infty,\, f^{M+1-j}(K)}\\
&\le \left\| \psi \right\|_{\infty}\left\|  \frac{1}{\left(\sum_{k=1}^{M}|w^{[k]}|\right)\circ f^{-M+j-1}} \right\|_{\infty,\, f^{M+1-j}(K)}<\varepsilon,
\end{aligned}
            \end{equation}
for all $j=1,\cdots,M$. Moreover, since $\varphi_M=\frac{\sum_{n=1}^{M}((e_n\psi)\circ f^{-1})w^{[M-n]}}{\left( \sum_{n=1}^{M}\left|w^{[n]}\right| \right)\circ f^{-1}}$, \eqref{eqT11} implies that
\begin{equation}\label{eqT14}
    \left\| C_{w,f}(\varphi_M)-\varphi \right\|_{\infty}=\left\| \frac{\sum_{n=1}^{M}\left| w^{[M-n+1]} \right|\psi}{\sum_{n=1}^{M}\left|w^{[n]}\right|}-\varphi \right\|_{\infty}=\left\|\psi-\varphi  \right\|_{\infty}<\varepsilon.
\end{equation}
Therefore, by \eqref{eqT13} and \eqref{eqT14}, we obtain that $0=\varphi_0,\cdots, \varphi_M, \varphi$ is an $\varepsilon$-chain for $C_{w,f}$.

            \item \underline{\text{Step 2:}} Take $\delta>0$ such that $\left\| \phi_1 -\phi_2 \right\|_{\infty}<\delta$ implies $\left\| C_{w,f}(\phi_1 -\phi_2 )\right\|_{\infty}<\eps$ for all $\phi_1,\phi_2\in C_0(\Omega)$. Using the same argument as in Step 1, with $(C_{w,f})^{-1}=C_{\frac{1}{w\circ f^{-1}},f^{-1}}$ in place of $C_{w,f}$, we obtain that, for every $\varphi\in C_0(\Omega)$, there exists a $\delta$-chain for $(C_{w,f})^{-1}$ from $0$ to $\varphi$.
        \end{itemize}
        Now, take $\varphi\in C_{0}(\Omega)$. By Step 2, there exists a $\delta$-chain for $(C_{w,f})^{-1}$ from $0$ to $\varphi$, say 
        $$0, \phi_1, \cdots, \phi_{n_1},\varphi\quad \text{for some }n_1\in \N.$$
        Hence, $\varphi, \phi_{n_1}, \cdots, \phi_{1},0$ is an $\eps$-chain for $C_{w,f}$. By Step 1, there exists an $\eps$-chain for $C_{w,f}$ from $0$ to $\varphi$, say $0, \psi_1, \cdots, \psi_{n_2},\varphi$ for some $n_2\in \N$. Therefore, 
        $$\varphi, \phi_{n_1}, \cdots, \phi_{1},0,\psi_1, \cdots, \psi_{n_2},\varphi$$
        is an $\eps$-chain for $C_{w,f}$ from $\varphi$ to itself. Since $\eps>0$ and $\varphi \in C_0(\Omega)$ are arbitrary, we obtain that $C_{w,f}$ is chain recurrent.
\end{proof}
\begin{remark}
    Applying Theorem~\ref{teosufc0} to Example~\ref{exc0cb}, we recover the characterization of chain recurrence for weighted backward shifts on $c_0(\Z)$ given in \cite[Theorem~22]{ABM}.
\end{remark}

  Applying Theorem~\ref{teosufc0} to the weighted translation operators $T_w:C_0(\R)\to C_0(\R)$ presented in Example~\ref{ExPC1}, we obtain the following result.
  \begin{corollary}\label{corC}
Let $w:\R\to\R$ be a continuous function that satisfies condition (C2). Then the weighted translation operator $T_w:C_0(\R)\to C_0(\R)$ is chain recurrent if and only if 
$$\sum_{n=1}^{\infty}\frac{1}{\left|w(x-n)\cdots w(x-1)\right|}=\infty\quad\text{and}\quad\sum_{n=1}^{\infty}\left|w(x)\cdots w(x+n-1)\right|=\infty \quad \text{for every }x\in \R.$$
  \end{corollary}
  For the following examples, we need the next lemma, which characterizes distributional chaos in the context of weighted translation operators on $C_0(\R)$. Recall that an operator $T:X\to X$ on a Banach space $X$ is {\it distributionally chaotic} if there exist an uncountable set $\Gamma \subset X$ and $\varepsilon > 0$ such that each pair $(x,y)$ of distinct points in $\Gamma$
		is a {\em distributionally chaotic pair for $T$}, in the sense that
		\[
		\liminf_{k\to \infty}\frac{\text{card}\left( \{n \in \left\{ 1, \cdots, k \right\} : \left\| T^n(x-y) \right\| < \varepsilon\} \right)}{k}=0
		\]
		and
		\[
		\limsup_{k\to \infty}\frac{\text{card}\left( \{n \in \left\{ 1, \cdots, k \right\} : \left\| T^n(x-y) \right\| < \tau \} \right)}{k}=1 \ \text{ for all } \tau > 0,
		\]
		where $\text{card}(A)$ denotes the cardinality of the set $A\subset \N.$ 
        \begin{lemma}[{\cite[Corollary 48]{BerBonPin26}}]\label{lemcorc0}
            Let $w:\R\to\R$ be a bounded continuous function such that $w(x)\ne 0$ for all $x\in \R$. Suppose that
\begin{equation}\label{coreqcon}
    \lim_{n \to \infty} \sup_{x \in (0,1)} |w(x-n) \cdots w(x-1)| = 0.
\end{equation}
Then the weighted translation operator $T_w:C_0(\R)\to C_0(\R)$ is distributionally chaotic if and only if
\begin{equation}\label{coreqconq}
    \inf_{k \in \N} \Big(\sup_{N \in \N} \frac{\card\{1 \leq n \leq N : |w(x) \cdots w(x+n-1)| > k \text{ for some } x \in \R\}}{N}\Big) > 0.
\end{equation}
        \end{lemma}  
        To illustrate the use of our results, we present the following examples showing that the properties of chain recurrence and distributional chaos are independent in the context of weighted translation operators on $C_0(\R)$. For works focused on distributional chaos for weighted composition operators, we refer the reader to \cite{BerBonPin26, Chen, Pinto}. For more general works devoted to this property in the context of linear dynamics, we refer the reader to \cite{BBMP, BBPW, Chi}.
\begin{example}
Consider the weighted translation operator $T_w: C_0(\R)\to C_0(\R) $ defined by 
        \[
w(x)=
\begin{cases}
\frac{1}{2}, & x\leq 0,\\
\frac{1}{2}+\frac{3}{2}x, & 0<x<1,\\
\frac{5}{4}+\frac{3}{4}\cos(2\pi x), & x\geq 1.
\end{cases}
\]     
Since $|w(x-n)\cdots w(x-1)|=\frac{1}{2^n}$ for all $x\in (0,1)$ and $n\in\N$, condition \eqref{coreqcon} holds. Now, fix $k\in\N$. Take $N_0\in \N$ such that
\begin{equation}\label{eqexc01}
    \frac{\operatorname{card}\overset{:=J}{\overbrace{\left\{ 1\le n\le N_0: 2^n>k \right\}}}}{N_0}>\frac{1}{2}.
\end{equation}
For each $n\in J$ we have $|w(1) \cdots w(n)|=2^n> k$. Then 
\begin{equation}\label{eqexc02}
    J\subset \{1 \leq n \leq N_0 : |w(x) \cdots w(x+n-1)| > k \text{ for some } x \in \R\}.
\end{equation}
By \eqref{eqexc01} and \eqref{eqexc02}, we obtain 
$$\frac{\operatorname{card}\{1 \leq n \leq N_0 : |w(x) \cdots w(x+n-1)| > k \text{ for some } x \in \R\}}{N_0}>\frac{1}{2}.$$
Since $k\in\N$ is arbitrary, we obtain \eqref{coreqconq}. Therefore, by Lemma \ref{lemcorc0}, $T_w$ is distributionally chaotic. On the other hand, since 
$$\sum_{n=1}^{\infty}\left|w\left( 1+\frac{1}{2} \right)\cdots w\left( n+\frac{1}{2} \right)\right|=\sum_{n=1}^{\infty}\frac{1}{2^n}<\infty,$$
by Corollary \ref{corC}, we obtain that $T_w$ is not chain recurrent.
\end{example}
\begin{example}
   Consider the weighted translation operator $T_w: C_0(\R)\to C_0(\R) $ where 
        \[
w(x)=
\begin{cases}
\frac{1}{2}, & x\leq 0,\\
\frac{1}{2}+\frac{1}{2}x, & 0<x<1,\\
1, & x\geq 1.
\end{cases}
\]      
Since $|w(x-n)\cdots w(x-1)|=\frac{1}{2^n}$ for all $x\in (0,1)$, condition \eqref{coreqcon} holds. Since
$$|w(x) \cdots w(x+n-1)|\le 1\quad \text{for all }x\in\R,$$
condition \eqref{coreqconq} is not satisfied. Therefore, by Lemma \ref{lemcorc0}, $T_w$ is not distributionally chaotic. On the other hand, since $|w(x)|\le 1$ for all $x\in \R$, we obtain that 
\begin{equation}\label{corc02}
    \sum_{n=1}^{\infty}\frac{1}{\left|w(x-n)\cdots w(x-1)\right|}=\infty \quad \text{for all }x\in \R.
\end{equation}
Since $w\equiv1$ on $[1,\infty)$, for each $x \in \R$ there exists $C_x>0$ such that $\left|w(x)\cdots w(x+n-1)\right|=C_x$ for all sufficiently large $n\in\N$. Hence, 
\begin{equation}\label{corc021}
    \sum_{n=1}^{\infty}\left|w(x)\cdots w(x+n-1)\right|=\infty \quad \text{for all }x\in \R.
\end{equation}
By \eqref{corc02}, \eqref{corc021} and Corollary \ref{corC}, we obtain that $T_w$ is chain recurrent.
\end{example}

 \section{The case of the space $C_b(\Omega)$}
 We now present the main result of this section, which characterizes the chain recurrence property for weighted composition operators on spaces of the form $C_b(\Omega)$. The proof follows the same lines as that of Theorem~\ref{teosufc0}, with some modifications. 
\begin{theorem}\label{sufcb}
    Let $(\Omega,f,w)$ be an invertible system. Then the weighted composition operator $C_{w,f}$ on the space $C_b(\Omega)$ is chain recurrent if and only if
    \begin{equation}\label{prin2}
\lim_{N\to \infty}\inf_{x\in\Omega}\sum_{n=1}^{N}\left|w^{[-n]}(x)\right|=\infty\quad\text{and}\quad\lim_{N\to \infty}\inf_{x\in\Omega}\sum_{n=1}^{N}\left|w^{[n]}(x)\right|=\infty .
    \end{equation}
    \end{theorem} 
\begin{proof}
($\Rightarrow$): Suppose that $C_{w,f}$ is chain recurrent. Fix $L>0$ and consider the constant function $\varphi\equiv L$. Since $C_{w,f}$ is chain recurrent, there exists a 1-chain for $C_{w,f}$ from $\varphi_0:=0$ to $\varphi$, say 
    $$\varphi_0=0,\varphi_1,\cdots, \varphi_k,\varphi_{k+1}:= \varphi\quad \text{for some }k\in \N.$$
    Thus, for each $j\in \{0,\cdots, k\}$ there exists $\psi^{(j)}\in C_b(\Omega)$ such that 
    $$\varphi_{j+1}=C_{w,f}(\varphi_{j})+\psi^{(j)}\quad \text{and}\quad \left\|\psi^{(j)}  \right\|_{\infty}<1.$$
    Then we can write $\varphi=\varphi_{k+1}=\sum_{j=0}^{k}C_{w,f}^{k-j}(\psi^{(j)})$. Hence, for all $x\in\Omega$ we have 
    $$L=\left| \psi^{(k)}(x)+\sum_{j=0}^{k-1}w^{[k-j]}(x) \psi^{(j)}(f^{k-j}(x)) \right|\le 1+\sum_{j=0}^{k-1}|w^{[k-j]}(x)|.$$
    Since $L>0$ and $x\in \Omega$ are arbitrary, we obtain $\lim_{N\to\infty}\inf_{x\in\Omega}\sum_{j=1}^{N}\left| w^{[j]}(x) \right|=\infty.$ Since $C_{w,f}$ is chain recurrent, so is $C_{w,f}^{-1}$. Applying the same argument as above with $C_{w,f}^{-1}$ in place of $C_{w,f}$, we obtain $\lim_{N\to\infty}\inf_{x\in\Omega}\sum_{j=1}^{N}\left| w^{[-j]}(x) \right|=\infty.$ 

   ($\Leftarrow$): Fix $\eps>0$. We divide our argument into two parts:
\begin{itemize}
    \item \underline{\text{Step 1:}} In this part, we prove that, for all $\varphi\in C_b(\Omega)$, there is an $\varepsilon$-chain for $C_{w,f}$ from 0 to $\varphi$. Fix $\varphi\in C_b(\Omega)$. By \eqref{prin2}, there exists $M\in \N$ such that
    \begin{equation}\label{prin3}
        \left\| \frac{1}{\sum_{n=1}^{M}\left|w^{[n]}\right|} \right\|_{\infty}\le \frac{\eps}{2(\left\| \varphi \right\|_{\infty}+1)}.
    \end{equation}
    Define $\varphi_0:=0$ and 
    $$\varphi_j:=C_{w,f}(\varphi_{j-1})+\frac{(e_j\varphi)\circ f^{-M+j-1}}{\left(\sum_{k=1}^{M}|w^{[k]}|\right)\circ f^{-M+j-1}},\quad \text{for }j\in \{1,\cdots, M\},$$
            where $e_{j}:\Omega\to \K$ satisfies $e_jw^{[M-j+1]}=\left| w^{[M-j+1]} \right|$. Using \eqref{prin3} and arguing as in \eqref{eqT13} and \eqref{eqT14}, we obtain that $0=\varphi_0,\cdots, \varphi_M, \varphi$ is an $\varepsilon$-chain for $C_{w,f}$.
    \item \underline{\text{Step 2:}} Take $\delta>0$ such that $\left\| \phi_1 -\phi_2 \right\|_{\infty}<\delta$ implies $\left\| C_{w,f}(\phi_1 -\phi_2 )\right\|_{\infty}<\eps$ for all $\phi_1,\phi_2\in C_b(\Omega)$. Using the same argument as in Step 1, with $(C_{w,f})^{-1}=C_{\frac{1}{w\circ f^{-1}},f^{-1}}$ in place of $C_{w,f}$, we obtain that, for every $\varphi\in C_b(\Omega)$, there exists a $\delta$-chain for $(C_{w,f})^{-1}$ from $0$ to $\varphi$.        
\end{itemize}
Now, take $\varphi\in C_{b}(\Omega)$. By Step 2, there exists a $\delta$-chain for $(C_{w,f})^{-1}$ from $0$ to $\varphi$, say 
$$0, \phi_1, \cdots, \phi_{n_1},\varphi\quad \text{for some }n_1\in \N.$$
Hence, $\varphi, \phi_{n_1}, \cdots, \phi_{1},0$ is an $\eps$-chain for $C_{w,f}$. By Step 1, there exists an $\eps$-chain for $C_{w,f}$ from $0$ to $\varphi$, say $0, \psi_1, \cdots, \psi_{n_2},\varphi$ for some $n_2\in \N$. Therefore, 
        $$\varphi, \phi_{n_1}, \cdots, \phi_{1},0,\psi_1, \cdots, \psi_{n_2},\varphi$$
        is an $\eps$-chain for $C_{w,f}$ from $\varphi$ to $\varphi$. Since $\eps>0$ and $\varphi \in C_b(\Omega)$ are arbitrary, we obtain that $C_{w,f}$ is chain recurrent.
\end{proof}
Applying Theorem~\ref{sufcb} to Example~\ref{exc0cb}, we obtain the following characterization of chain recurrence for weighted backward shifts on $\ell^\infty(\Z)$.
\begin{corollary}\label{colinfty}
    Suppose that the weighted backward shift $B_w$, with nonzero weights $w:=(w_n)_{n\in\Z}$, is an invertible operator on $\ell^\infty (\Z)$. Then $B_w$ is chain recurrent if and only if
    $$\lim_{N\to \infty}\inf_{n\in\Z}\sum_{j=0}^{N}\left| w_n\cdots w_{n+j} \right|=\infty\quad \text{and}\quad \lim_{N\to\infty}\inf_{n\in\Z}\sum_{j=0}^{N}\frac{1}{|w_{n-j}\cdots w_n|}=\infty.$$
\end{corollary}
The following corollary is a direct application of Theorem \ref{sufcb} to the context of weighted translation operators $T_w:C_b(\R)\to C_b(\R)$, presented in Example \ref{ExPC1}.
\begin{corollary}\label{corC1}
Let $w:\R\to\R$ be a continuous function that satisfies condition (C2). Then the weighted translation operator $T_w:C_b(\R)\to C_b(\R)$ is chain recurrent if and only if 
$$\lim_{N\to \infty}\inf_{x\in\R}\sum_{n=1}^{N}\frac{1}{\left|w(x-n)\cdots w(x-1)\right|}=\infty\quad\text{and}\quad\lim_{N\to \infty}\inf_{x\in\R}\sum_{n=1}^{N}\left|w(x)\cdots w(x+n-1)\right|=\infty. $$
  \end{corollary}

For the following examples, we need the next lemma, which characterizes the shadowing property in the context of bilateral weighted translation operators on $C_b(\R)$. Recall that an invertible operator $T:X\to X$ on a Banach space $X$ has the {\it shadowing property} if for every $\eps>0$, there exists $\delta>0$ such that every sequence $(x_j)_{j\in\mathbb{Z}}\subset X$, satisfying $\left\| T(x_j)-x_{j+1} \right\|\le \delta$ for all $j\in\Z$, is $\varepsilon$-shadowed by a real trajectory of $T$, that is, there exists $x\in X$ such that
\[
\left\| T^j(x)-x_{j} \right\|< \eps\quad \text{for all }j\in\mathbb{Z}.
\]
\begin{lemma}\cite[Corollary 34]{Pinto2}\label{pintolema}
Let $w:\R\to\R$ be a uniformly continuous function that satisfies condition (C2). Then the bilateral weighted translation operator $T_w: C_b(\R)\to C_b(\R)$ has the shadowing property if and only if one of the following conditions holds:  
        \begin{itemize}
            \item[\rm (a)] $\lim_{n\to \infty}\sup_{x\in \R}|w(x)\cdots w(x+n-1)|^{\frac{1}{n}}<1;$
            \item[\rm (b)] $\lim_{n\to \infty}\inf_{x\in \R}|w(x)\cdots w(x+n-1)|^{\frac{1}{n}}>1;$
            \item[\rm (c)] $\lim_{n\to \infty}\sup_{x\in (- \infty,-n+1]}|w(x)\cdots w(x+n-1)|^{\frac{1}{n}}<1$ and \\ 
            $\lim_{n\to \infty}\inf_{x\in [n, \infty)}|w(x-n)\cdots w(x-1)|^{\frac{1}{n}}>1$.
        \end{itemize} 
\end{lemma}
The examples below completely distinguish the properties of chain recurrence and shadowing in the context of translations. For works focused on the shadowing property for weighted composition operators, we refer the reader to \cite{DAnDarMai21, Pinto2}. For more general works devoted to this property in the context of linear dynamics, we refer the reader to \cite{BCDMP2018, BerPer, CirGolPuj}.
\begin{example}
Consider $w:\R\to\R$ defined by $w(x)=2$ for all $x\in \R$. Since 
$$|w(x)\cdots w(x+n-1)|=2^n\quad \text{for every }x\in \R\text{ and }n\in \N,$$
item (b) of Lemma \ref{pintolema} holds. Therefore, the bilateral weighted translation operator $T_w: C_b(\R)\to C_b(\R)$ has the shadowing property. On the other hand, we have 
$$\sum_{n=1}^{\infty}\frac{1}{\left|w(-n)\cdots w(-1)\right|}=\sum_{n=1}^{\infty}\frac{1}{2^n}<\infty.$$
Hence, by Corollary \ref{corC1}, $T_w$ is not chain recurrent.
\end{example}
\begin{example}
Consider the bilateral translation operator $\mathcal{T}:C_b(\R)\to C_b(\R)$. Since $w(x)=1$ for every $x\in \R$, the condition of Corollary \ref{corC1} follows automatically. Then $\mathcal{T}$ is chain recurrent. On the other hand, since $|w(x)\cdots w(x+n-1)|=1$ for all $x\in \R$ and $n\in \N$, none of items (a)--(c) of Lemma \ref{pintolema} holds. Therefore, $\mathcal{T}$ does not have the shadowing property.
\end{example}
    \section{The case of the space $L^p(\mu)$}
    We begin this section with the following sufficient condition.
    \begin{theorem}\label{TheoSufLP}
        Let $(X, \mathcal{B}, \mu, f,w)$ be an admissible measurable system in which $f$ preserves $\mu$, that is, $\mu(f^{-1}(B))=\mu(B)$ for every $B\in\mathcal{B}$. Suppose that for all $A\in \mathcal{B}^{+}_{\operatorname{fin}}$ we have 
        \begin{equation}\label{condTheoSufLP}
            \lim_{n\to \infty}\int_{A}^{}\frac{1}{\left( \sum_{k=1}^{n}\left| w^{[k]} \right| \right)^p}\,d\mu=0\quad \text{and}\quad\lim_{n\to \infty}\int_{A}^{}\frac{1}{\left( \sum_{k=1}^{n}\left| w^{[-k]} \right| \right)^p}\,d\mu=0.
        \end{equation}
        Then the weighted composition operator $C_{w,f}:L^p(\mu)\to L^p(\mu)$ is chain recurrent.
    \end{theorem}
    \begin{proof}
Fix $\varepsilon>0$. We divide our argument into two parts:
\begin{itemize}
    \item \underline{\text{Step 1:}} In this part, we prove that, for every $\varphi\in L^p(\mu)$, there exists an $\varepsilon$-chain for $C_{w,f}$ from $0$ to $\varphi$. Fix $\varphi\in L^p(\mu)$. By the density of simple functions in $L^p(\mu)$, there exists $\psi:=\sum_{i=1}^{N}\alpha_i\chi_{A_i}$, where $N\in\N$, $\alpha_i\in\K$ and $A_i\in\mathcal{B}^{+}_{\operatorname{fin}}$, for $i\in\{1,\cdots, N\}$, such that
    \begin{equation}\label{eqTLP1}
        \|\varphi-\psi\|_p<\varepsilon.
    \end{equation}
    By hypothesis, there exists $M\in\mathbb{N}$ such that
    \begin{equation}\label{eqTLP2}
        \sum_{i=1}^{N}|\alpha_i|\left(\int_{A_i}\frac{1}{\left(\sum_{k=1}^{M}|w^{[k]}|\right)^p}\,d\mu\right)^{1/p}<\varepsilon.
    \end{equation}
    Define $\varphi_0:=0$ and 
    $$\varphi_j:=C_{w,f}(\varphi_{j-1})+\frac{(e_j\psi)\circ f^{-M+j-1}}{\left(\sum_{k=1}^{M}|w^{[k]}|\right)\circ f^{-M+j-1}},\quad \text{for }j\in \{1,\cdots, M\},$$
    where $e_j:X\to\mathbb{K}$ is a measurable function satisfying $e_jw^{[M-j+1]}=|w^{[M-j+1]}|$ almost everywhere. Since $f$ preserves $\mu$, by \eqref{eqTLP2} we obtain
    \begin{equation}
        \begin{aligned}
        \label{eqTLP3}
        \|C_{w,f}(\varphi_{j-1})-\varphi_j\|_p&=\left\|\frac{(e_j\psi)\circ f^{-M+j-1}}{\left(\sum_{k=1}^{M}|w^{[k]}|\right)\circ f^{-M+j-1}}\right\|_p\\
        &=\left(\int_X\frac{|\psi|^p}{\left(\sum_{k=1}^{M}|w^{[k]}|\right)^p}\,d\mu\right)^{1/p}\\
        &\le\sum_{i=1}^{N}|\alpha_i|\left(\int_{A_i}\frac{1}{\left(\sum_{k=1}^{M}|w^{[k]}|\right)^p}\,d\mu\right)^{1/p}<\varepsilon,
    \end{aligned}
    \end{equation}
    for every $j=1,\ldots,M$. Moreover, since $\varphi_M=\frac{\sum_{n=1}^{M}((e_n\psi)\circ f^{-1})w^{[M-n]}}{\left( \sum_{n=1}^{M}\left|w^{[n]}\right| \right)\circ f^{-1}}$, \eqref{eqTLP1} implies that
    \begin{equation}\label{eqTLP4}
        \|C_{w,f}(\varphi_M)-\varphi\|_p=\left\| \frac{\sum_{j=1}^{M}|w^{[M-j+1]}|\psi}{\sum_{k=1}^{M}|w^{[k]}|}-\varphi \right\|_p=\|\psi-\varphi\|_p<\varepsilon.
    \end{equation}
    Therefore, by \eqref{eqTLP3} and \eqref{eqTLP4}, we obtain that $0=\varphi_0,\varphi_1,\ldots,\varphi_M,\varphi$ is an $\varepsilon$-chain for $C_{w,f}$.

    \item \underline{\text{Step 2:}} Take $\delta>0$ such that $\|C_{w,f}(\phi_1-\phi_2)\|_p<\varepsilon$ whenever $\|\phi_1-\phi_2\|_p<\delta$ for all $\phi_1,\phi_2\in L^p(\mu)$. Using the same argument as in Step 1, with $(C_{w,f})^{-1}=C_{\frac{1}{w\circ f^{-1}},f^{-1}}$ in place of $C_{w,f}$, we obtain that, for every $\varphi\in L^p(\mu)$, there exists a $\delta$-chain for $(C_{w,f})^{-1}$ from $0$ to $\varphi$.
\end{itemize}
Now, take $\varphi\in L^p(\mu)$. By Step 2, there exists a $\delta$-chain for $(C_{w,f})^{-1}$ from $0$ to $\varphi$, say $0,\phi_1,\cdots,\phi_m,  \varphi$ for some $m\in\N_0$. Hence, $\varphi,\phi_m,\cdots,\phi_1,  0$ is an $\varepsilon$-chain. By Step 1, there exists an $\varepsilon$-chain for $C_{w,f}$ from $0$ to $\varphi$, say $0,\psi_1,\ldots,\psi_n,\varphi$ for some $n\in\N_0$. Therefore,
$$\varphi,\phi_m,\ldots,\phi_1,0,\psi_1,\ldots,\psi_n,\varphi$$
is an $\varepsilon$-chain for $C_{w,f}$ from $\varphi$ to itself. Since $\varepsilon>0$ and $\varphi\in L^p(\mu)$ are arbitrary, we conclude that $C_{w,f}$ is chain recurrent.
    \end{proof}
    \begin{remark}\label{rmkTheoLP}
        In the setting of Theorem \ref{TheoSufLP}, suppose that there exists an algebra of sets $\mathcal{A}$ generating the $\sigma$-algebra $\mathcal{B}$ and an increasing sequence $(A_n)_{n\in\mathbb{N}}$ in $\mathcal{A}$ such that $\mu(A_n)<\infty$ for every $n\in\mathbb{N}$ and $\bigcup_{n\in\mathbb{N}}A_n=X$. Then, requiring the limits in condition \eqref{condTheoSufLP} to hold only for sets $A\in\mathcal{A}$ with $0<\mu(A)<\infty$, we obtain the same conclusion. Indeed, it suffices to observe that the linear span of $\{\chi_A:A\in\mathcal{A},\,\mu(A)<\infty\}$ is dense in $L^p(\mu)$.
    \end{remark}
    Applying Theorem \ref{TheoSufLP} to the setting of bilateral weighted translation operators $T_w:L^p(\R)\to L^p(\R)$ presented in Example \ref{exLPT}, and using Remark \ref{rmkTheoLP} with $\mathcal{A}$ taken to be the algebra generated by intervals of positive and finite Lebesgue measure, we obtain the following corollary.
\begin{corollary}
    Let $w:\R\to \R\setminus\{0\}$ be a measurable function that satisfies the condition (M3). Suppose that for all $a,b\in \R$, with $a<b$, we have
    $$\lim_{n\to \infty}\int_{a}^{b}\frac{1}{\left( \sum_{k=1}^{n}\left| w(x)\cdots w(x+k-1) \right| \right)^p}\,dx=0\quad \text{and}\quad\lim_{n\to \infty}\int_{a}^{b}\frac{1}{\left( \sum_{k=1}^{n}\left| \frac{1}{w(x-1)\cdots w(x-k)} \right| \right)^p}\,dx=0.$$
    Then the weighted translation operator $T_w: L^p(\R)\to L^p(\R)$ is chain recurrent.
\end{corollary}
    We say that an admissible measurable system $(X, \mathcal{B}, \mu, f,w)$ is {\it dissipative} if there exists $W\in \mathcal{B}^{+}_{\operatorname{fin}}$ such that $X = \bigsqcup_{k\in \Z} f^k(W)$. In this case, we say that $(X, \mathcal{B}, \mu, f,w)$ is {\it generated by} $W$. We now recall the definition of bounded distortion given in \cite[Definition~19]{Nilson12}, which generalizes the one in \cite[Definition~2.6.4]{DAnDarMai21}.
    \begin{definition}
        Let $(X, \mathcal{B}, \mu, f,w)$ be a dissipative admissible measurable system, generated by $W$. We say that $(X, \mathcal{B}, \mu, f,w)$ is of {\it bounded distortion} if there is a constant $K>0$ such that
        \begin{equation}\label{BD}
            \frac{1}{K}\frac{\mu_{-k}(f^k(W))}{\mu(W)}\leq \frac{\mu_{-k}(f^k(B))}{\mu(B)}\leq K\frac{\mu_{-k}(f^k(W))}{\mu(W)}
        \end{equation}
for all $k\in\mathbb{Z}$ and all measurable sets $B\subset W$ with $\mu(B)>0$.
    \end{definition}
Under the assumptions of dissipativity and bounded distortion, we obtain the following characterization of the chain recurrence property for weighted composition operators on $L^p(\mu)$. The strategy of our proof is inspired by that of \cite[Theorem SN]{DAnDarMai21}. More precisely, we use suitable semiconjugacies to transfer the known characterization of chain recurrence for weighted backward shifts on $\ell^p(\Z)$ (Lemma \ref{LCR2}) to our setting.
    \begin{theorem}\label{TeoLpcond}
    Let $(X, \mathcal{B}, \mu, f,w)$ be a dissipative admissible measurable system, generated by $W$. Suppose that $(X, \mathcal{B}, \mu, f,w)$ is of bounded distortion. Then the weighted composition operator $C_{w,f}: L^p(\mu)\to L^p(\mu)$ is chain recurrent if and only if
        \begin{equation}\label{eqtheolpd}
            \sum_{n=1}^{\infty}\frac{1}{\left(\mu_{-n}(f^n(W))\right)^{1/p}}=\infty \quad\text{and}\quad \sum_{n=1}^{\infty}\frac{1}{\left(\mu_n(f^{-n}(W))\right)^{1/p}}=\infty.
        \end{equation}
    \end{theorem}
    \begin{proof}
        ($\Rightarrow$): Suppose that $C_{w,f}$ is chain recurrent. Consider the bilateral weighted backward shift $B_u$ on $\ell^p(\mathbb{Z})$, where the sequence $u:=(u_k)_{k\in\mathbb{Z}}$ is defined by
\[
u_k:=\left(\frac{\mu_{-k+1}(f^{k-1}(W))}{\mu_{-k}(f^k(W))}\right)^{\frac{1}{p}}.
\]
By \cite[Theorem 21]{Nilson12}, there exists a surjective continuous linear operator $\Pi:L^p(\mu)\to \ell^p(\mathbb{Z})$ such that $\Pi\circ C_{w,f} =B_u\circ \Pi$. Thus, by Lemma \ref{LCR1}, $B_u$ is chain recurrent. Therefore, by Lemma \ref{LCR2}, we obtain 
\[
\sum_{n=1}^{\infty}\frac{1}{|u_{-n+1}\cdots u_{0}|}=\sum_{n=1}^{\infty}|u_1\cdots u_n|=\infty.
\]
Since, for each $n\in\N$,
\[
\frac{1}{|u_{-n+1}\cdots u_{0}|}=\left(\frac{\mu(W)}{\mu_n(f^{-n}(W))}\right)^{1/p}
\quad\text{and}\quad
|u_1\cdots u_n|=\left(\frac{\mu(W)}{\mu_{-n}(f^n(W))}\right)^{1/p},
\]
we obtain \eqref{eqtheolpd}.

($\Leftarrow$): By \eqref{eqtheolpd} and Lemma \ref{LCR2}, we obtain that $B_u$, presented in implication ($\Rightarrow$), is chain recurrent. To prove this implication, we need the following steps:
\begin{itemize}
    \item \underline{\text{Step 1}}: In this first part we prove that for every measurable set $A\subset f^j(W)$ of finite measure, for some $j\in \Z$, and every $\varepsilon>0$, there exists an $\varepsilon$-chain for $C_{w,f}$ from $\chi_A$ to itself. Fix $j\in \Z$, $\varepsilon>0$ and a measurable set $A\subset f^j(W)$ of finite measure. Consider the map
    $$\begin{matrix}
J_A: & \ell^p(\Z) & \to & L^p(\mu)  \\
 & (a_n)_{n\in\Z} & \mapsto  & \sum_{n\in\Z}^{}\frac{a_nw^{[-n+1]}\chi_{f^{n-1}(A)}}{\left( \mu_{-n+1}(f^{n-1}(W)) \right)^{1/p}}
\end{matrix}$$
Let $K>0$ be the constant from \eqref{BD}. By \eqref{BD}, first for simple functions and then by approximation, we have $\|C_{w,f}^{-n}(\varphi)\|_p^p\leq K\frac{\mu_{-n}(f^n(W))}{\mu(W)}\|\varphi\|_p^p$ for every $n\in\Z$ and every $\varphi\in L^p(\mu)$ vanishing outside $W$. Since $C_{w,f}^j(\chi_A)$ vanishes outside $W$, we have
$$\begin{aligned}
\|J_A((a_n)_{n\in\Z})\|_p^p
&=\sum_{n\in\Z}|a_n|^p\frac{\mu_{-n+1}(f^{n-1}(A))}{\mu_{-n+1}(f^{n-1}(W))}
\leq K\|C_{w,f}^{-j}\|^{p}_p\|C_{w,f}^j\|^{p}_p\frac{\mu(A)}{\mu(W)}\left\| (a_n)_{n\in\Z} \right\|_p^{p}
\end{aligned}$$
    for all $(a_n)_{n\in\Z}\in \ell^p(\Z)$. Thus, $J_A$ is well-defined and continuous. Moreover, for every $(a_n)_{n\in\Z}\in\ell^p(\Z)$, we have
\[
\begin{aligned}
C_{w,f}(J_A((a_n)_{n\in\Z}))
&=\sum_{n\in\Z}\frac{a_nw^{[-n+2]}\chi_{f^{n-2}(A)}}{\bigl(\mu_{-n+1}(f^{n-1}(W))\bigr)^{1/p}}\\
&=\sum_{n\in\Z}\frac{a_{n+1}w^{[-n+1]}\chi_{f^{n-1}(A)}}{\bigl(\mu_{-n}(f^n(W))\bigr)^{1/p}}\\
&=\sum_{n\in\Z}\frac{u_na_{n+1}w^{[-n+1]}\chi_{f^{n-1}(A)}}{\bigl(\mu_{-n+1}(f^{n-1}(W))\bigr)^{1/p}}\\
&=J_A(B_u((a_n)_{n\in\Z})).
\end{aligned}
\]
Consequently, $J_A\circ B_u=C_{w,f}\circ J_A$. Thus, by Lemma \ref{LCR1}, $C_{w,f}|_{J_A(\ell^p(\Z))}$ is chain recurrent. In particular, since $\chi_A \in J_A(\ell^p(\Z))$, there exists an $\varepsilon$-chain for $C_{w,f}$ from $\chi_A$ to $\chi_A$.
\item \underline{\text{Step 2}}: In this last part, we prove that for all $\varphi \in L^p(\mu)$ and for all $\varepsilon>0$ there exists an $\varepsilon$-chain for $C_{w,f}$ from $\varphi$ to itself. Fix $\varphi \in L^p(\mu)$ and $\varepsilon>0$. Take $\delta>0$ with $\delta<\varepsilon/2$ such that $\|C_{w,f}(\phi_1-\phi_2)\|_p<\varepsilon/2$ whenever $\|\phi_1-\phi_2\|_p<\delta$ for all $\phi_1,\phi_2\in L^p(\mu)$. Since $X=\bigsqcup_{j\in\Z}f^j(W)$, by the density of simple functions in $L^p(\mu)$, there exists $N\in \N$ such that for each $j\in\{-N,\cdots, N\}$ there exist $r_j\in\N$, measurable sets with finite measure $A_{j,1},\cdots,A_{j,r_j}\subset f^j(W)$ and scalars $\alpha_{j,1},\cdots,\alpha_{j,r_j}\in \K$ such that
$$\left\| \varphi - \psi \right\|_p<\delta,\quad \text{where }\,\psi:=\sum_{j=-N}^{N}\sum_{i=1}^{r_j}\alpha_{j,i}\chi_{A_{j,i}}.$$
Define $M:=\max_{j,i}|\alpha_{j,i}|+1$ and $L:=\sum_{j=-N}^N r_j$. By Step 1, for each $j\in\{-N,\cdots, N\}$ and $i\in \{1,\cdots , r_j\}$ there exists an $\frac{\varepsilon}{2ML}$- chain for $C_{w,f}$ from $\chi_{A_{j,i}}$ to itself, say
\begin{equation}\label{123e}
    \chi_{A_{j,i}},\psi_{j,i}^{(1)},\cdots,\psi_{j,i}^{(s_{i,j})},\chi_{A_{j,i}}\quad \text{for some }\, s_{i,j}\in \N_0.
\end{equation}
By repeating the chains if necessary, we may assume that $s_{i,j}\geq 2$ for all $i,j$. Define $R:=\prod_{j=-N}^{N}\prod_{i=1}^{r_j}(s_{i,j}+1)$ and for each $j\in\{-N,\cdots, N\}$ and $i\in \{1,\cdots , r_j\}$ consider the sequence $(\varphi_{i,j}^{(n)})_{n=0}^{R}$ given by 
$$\varphi_{i,j}^{(n)}:=\begin{cases}
\chi_{A_{j,i}},&\text{if }\,n=m(s_{i,j}+1)\,\text{ where }\, m\in\left\{ 0,1,\cdots, \frac{R}{s_{i,j}+1}\right\};\\
\psi_{j,i}^{(\ell)},&\text{if }\,n=m(s_{i,j}+1)+\ell\,\text{ for }\, m\in\left\{ 0,1,\cdots, \frac{R}{s_{i,j}+1}-1\right\}\text{ and }\ell\in\left\{ 1,\cdots,s_{i,j} \right\}.
\end{cases}$$
By \eqref{123e}, for each $j\in\{-N,\cdots, N\}$ and $i\in \{1,\cdots , r_j\}$ we have
\begin{equation}\label{12345}
    \left\| C_{w,f}(\varphi_{i,j}^{(n)})-\varphi_{i,j}^{(n+1)} \right\|_p<\frac{\varepsilon}{2ML},\quad \text{ for }\, n\in\left\{ 0,\cdots,R-1 \right\}.
\end{equation}
For each $n\in \left\{ 0,\cdots,R \right\}$ define $\varphi_n:= \sum_{j=-N}^{N}\sum_{i=1}^{r_j}\alpha_{j,i}\varphi_{i,j}^{(n)}$. Since $\varphi_0=\psi$, by the definition of $\delta$ and \eqref{12345} we obtain
\begin{equation}\label{1231a}
    \begin{aligned}
\left\| C_{w,f}(\varphi)- \varphi_1 \right\|_p&\le \left\| C_{w,f}(\varphi_0)- \varphi_1 \right\|_p+\left\|C_{w,f}(\varphi)-C_{w,f}(\psi)  \right\|_p\\
&\le   \sum_{j=-N}^{N}\sum_{i=1}^{r_j}|\alpha_{j,i}| \left\| \left( C_{w,f}(\varphi_{i,j}^{(0)})-\varphi_{i,j}^{(1)} \right) \right\|_p+\frac{\varepsilon}{2}\\
&< \sum_{j=-N}^{N}\sum_{i=1}^{r_j}M\frac{\varepsilon}{2ML}+\frac{\varepsilon}{2}=\varepsilon.
\end{aligned}
\end{equation}
Analogously, we obtain that 
\begin{equation}\label{1231b}
    \left\| C_{w,f}(\varphi_n)- \varphi_{n+1} \right\|_p<\varepsilon\,\text{ for all }n\in\{1,\cdots, R-2\}\quad \text{and}\quad \left\| C_{w,f}(\varphi_{R-1})-\varphi \right\|_p<\varepsilon.
\end{equation}
By \eqref{1231a} and \eqref{1231b}, the sequence $\varphi, \varphi_1,\cdots, \varphi_{R-1},\varphi$ is an $\varepsilon$-chain.
\end{itemize}
By Step 2, we obtain that for all $\varphi\in L^p(\mu)$ and $\varepsilon>0$  there exists an $\varepsilon$-chain for $C_{w,f}$ from $\varphi$ to itself. Therefore, $C_{w,f}$ is chain recurrent.
\end{proof}
 Taking $X=\R$, $\mathcal{B}$ as the Borel $\sigma$-algebra on $\R$, $\mu$ as the Lebesgue measure, $f: x \in \R\mapsto x+1 \in \R $ and $w:\R\to \R\setminus\{0\}$ a measurable function satisfying condition (M3), we obtain that $(X, \mathcal{B}, \mu, f,w)$ is  a dissipative admissible measurable system generated by $W:=[0,1)$. Therefore, applying Theorem \ref{TeoLpcond} to the setting of weighted translation operators $T_w:L^p(\R)\to L^p(\R)$, we obtain the following corollary.

 \begin{corollary}\label{BDTRANk} Let $w:\R\to \R\setminus\{0\}$ be a measurable function that satisfies condition (M3). Suppose that there exists $K>0$ such that for all $a,b\in [0,1]$ with $a<b$ 
\begin{equation}\label{bdtran}
    \frac{1}{K}\int_0^1 |w^{[-k]}(x+k)|^p\,dx
\leq \frac{1}{b-a}\int_a^b |w^{[-k]}(x+k)|^p\,dx
\leq K\int_0^1 |w^{[-k]}(x+k)|^p\,dx,
\end{equation}     
for all $k\in\Z$. Then the weighted translation operator $T_w:L^p(\R)\to L^p(\R)$ is chain recurrent if and only if 
\begin{equation}\label{bdtran1}
    \sum_{n=1}^{\infty}\left(\int_0^1|w^{[-n]}(x+n)|^p\,dx\right)^{-1/p}=\infty
\quad\text{and}\quad
\sum_{n=1}^{\infty}\left(\int_0^1|w^{[n]}(x-n)|^p\,dx\right)^{-1/p}=\infty.
\end{equation}
 \end{corollary}
For the following example, we need the next lemma, which gives a necessary condition for mean Li-Yorke chaos in the context of weighted composition operators on the spaces $L^p(\mu)$. Recall that an operator $T:X\to X$ on a Banach space $X$ is {\it mean Li-Yorke chaotic} if there exists an uncountable set $S \subset X$ such that each pair $(x,y)$ of distinct points in $S$ is a {\em mean Li-Yorke pair for $T$}, in the sense that
\[
\liminf_{N \to \infty} \frac{1}{N} \sum_{n=1}^N \left\| T^n(x-y) \right\| = 0 
\ \ \text{ and } \ \ 
\limsup_{N \to \infty} \frac{1}{N} \sum_{n=1}^N \left\| T^n(x-y) \right\| > 0.
\]
\begin{lemma}[{\cite[Theorem 66]{BerBonPin26}}]\label{lemnilml}
    If a weighted composition operator $C_{w,f}$ on $L^p(\mu)$ is mean Li-Yorke chaotic, 
then there exists a nonempty countable family $(B_i)_{i \in I}$ of measurable sets of finite positive measure such that
$$\liminf_{N \to \infty} \frac{1}{N} \sum_{n=1}^N \mu_n(f^{-n}(B_i))^\frac{1}{p} = 0 \ \ \text{ for all } i \in I$$
and
\begin{equation}\label{MLY-eq2}
\sup \Big\{\frac{1}{N} \sum_{n=1}^N \frac{\mu_n(f^{-n}(B_i))}{\mu(B_i)} : i \in I, N \in \N \Big\} = \infty.
\end{equation}
\end{lemma}
The examples below completely distinguish the properties of chain recurrence and mean Li-Yorke chaos in the context of translations. For works focused on mean Li-Yorke chaos for weighted composition operators, we refer the reader to \cite{BerBonPin26, Pinto}. For more general works devoted to this property in the context of linear dynamics, we refer the reader to \cite{BBP, BBPW, Chi}.
\begin{example}
    Consider the translation operator $\mathcal{T}:L^p(\mu)\to L^p(\mu)$. Since $w\equiv 1$ and $f: x\in \R\mapsto x+1\in \R$, we obtain that
$$\mu_n(f^{-n}(B))=\mu(B)\quad \text{for every measurable set }B\subset \R. $$ 
Hence, \eqref{MLY-eq2} does not hold. Therefore, by Lemma \ref{lemnilml}, $\mathcal{T}$ is not mean Li-Yorke chaotic. On the other hand, since $w\equiv 1$, \eqref{bdtran} and \eqref{bdtran1} are trivially satisfied. Thus, by Corollary \ref{BDTRANk}, $\mathcal{T}$ is chain recurrent.
\end{example}
For the following example, we need the next lemma, which gives a sufficient condition for mean Li-Yorke chaos in the context of weighted composition operators on the spaces $L^p(\mu)$.
\begin{lemma}[{\cite[Theorem 68]{BerBonPin26}}]\label{lemnilml1}
    Consider a weighted composition operator $C_{w,f}$ on $L^p(\mu)$.
If there exists a nonempty countable family $(B_i)_{i \in I}$ of measurable sets of finite positive measure such that
\begin{equation}\label{MLY-eq1b}
\liminf_{N \to \infty} \frac{1}{N} \sum_{n=1}^N \mu_n(f^{-n}(B_i))^\frac{1}{p} = 0 \ \ \text{ for all } i \in I
\end{equation}
and
\begin{equation}\label{MLY-eq2b}
\sup \Big\{\frac{1}{N} \sum_{n=1}^N \frac{\mu_n(f^{-n}(B_i))^\frac{1}{p}}{\mu(B_i)^\frac{1}{p}} : i \in I, N \in \N \Big\} = \infty,
\end{equation}
then $C_{w,f}$ is mean Li-Yorke chaotic.
\end{lemma}

\begin{example}
    Define $a_1:=1$ and $b_1:=1$. Assume that, for some $k\in\N$, $a_1,\ldots,a_k,b_1,\ldots,b_k\in\N$ have already been defined. Choose $a_{k+1}\in\N$ sufficiently large so that
    \begin{equation}\label{exlpmean1}
        \frac{\overset{k}{\underset{\ell=1}{\sum}}\left( \overset{a_\ell}{\underset{j=1}{\sum}}2^{-j-\overset{\ell-1}{\underset{i=1}{\sum}}a_i+\overset{\ell-1}{\underset{i=1}{\sum}}b_i}+\overset{b_\ell}{\underset{j=1}{\sum}}2^{j-\overset{\ell}{\underset{i=1}{\sum}}a_i+\overset{\ell-1}{\underset{i=1}{\sum}}b_i} \right)+\overset{a_{k+1}}{\underset{j=1}{\sum}}2^{-j-\overset{k}{\underset{i=1}{\sum}}a_i+\overset{k}{\underset{i=1}{\sum}}b_i}}{a_{k+1}+\overset{k}{\underset{\ell=1}{\sum}}(a_{\ell}+b_{\ell})}<\frac{1}{k+1}.
    \end{equation}
    Finally, take $b_{k+1}\in\N$ sufficiently large so that
    \begin{equation}\label{exlpmean2}
        \frac{\overset{k+1}{\underset{\ell=1}{\sum}}\left( \overset{a_\ell}{\underset{j=1}{\sum}}2^{-j-\overset{\ell-1}{\underset{i=1}{\sum}}a_i+\overset{\ell-1}{\underset{i=1}{\sum}}b_i}+\overset{b_\ell}{\underset{j=1}{\sum}}2^{j-\overset{\ell}{\underset{i=1}{\sum}}a_i+\overset{\ell-1}{\underset{i=1}{\sum}}b_i} \right)}{\overset{k+1}{\underset{\ell=1}{\sum}}(a_{\ell}+b_{\ell})}>k+1.
    \end{equation}
    Define the measurable function $w:\R\to \R$ by
    $$w(x)=
\begin{cases}
    \frac{1}{2}, & \text{if } x>0;\\
    2, &\text{if }x\in(-\sum_{j=1}^{k}(a_j+b_j),-a_{k}-\sum_{j=1}^{k-1}(a_j+b_j)]\text{ for some }k\in\N;\\
    \frac{1}{2}, & \text{if } x\in(-a_{k+1}-\sum_{j=1}^{k}(a_j+b_j),-\sum_{j=1}^{k}(a_j+b_j)]\text{ for some }k\in\N_0.
\end{cases}$$
    Since $w$ is constant in each interval $(n,n+1]$, $n\in\Z$, it is easy to see that \eqref{bdtran} holds. Moreover, since
    $$\sum_{n=1}^{\infty}\left(\int_0^1|w^{[-n]}(x+n)|^p\,dx\right)^{-1/p}=\sum_{n=1}^{\infty}\frac{1}{2^{n}}<\infty,$$
    \eqref{bdtran1} is not satisfied. Therefore, by Corollary \ref{BDTRANk}, the weighted translation operator $T_w$ is not chain recurrent. Now, consider the subsequences $(N_k)_{k\in\N}$ and $(M_k)_{k\in\N}$ of $\N$ given by 
    $$N_k:=a_{k+1}+\overset{k}{\underset{\ell=1}{\sum}}(a_{\ell}+b_{\ell})\quad \text{and}\quad M_k:=\overset{k+1}{\underset{\ell=1}{\sum}}(a_{\ell}+b_{\ell})\quad \text{for }k\in\N.$$
    By \eqref{exlpmean1}, for each $k\in\N$, we have 
    $$\frac{1}{N_k} \sum_{n=1}^{N_k} \mu_n(f^{-n}([0,1]))^\frac{1}{p}=\frac{\overset{k}{\underset{\ell=1}{\sum}}\left( \overset{a_\ell}{\underset{j=1}{\sum}}2^{-j-\overset{\ell-1}{\underset{i=1}{\sum}}a_i+\overset{\ell-1}{\underset{i=1}{\sum}}b_i}+\overset{b_\ell}{\underset{j=1}{\sum}}2^{j-\overset{\ell}{\underset{i=1}{\sum}}a_i+\overset{\ell-1}{\underset{i=1}{\sum}}b_i} \right)+\overset{a_{k+1}}{\underset{j=1}{\sum}}2^{-j-\overset{k}{\underset{i=1}{\sum}}a_i+\overset{k}{\underset{i=1}{\sum}}b_i}}{a_{k+1}+\overset{k}{\underset{\ell=1}{\sum}}(a_{\ell}+b_{\ell})}<\frac{1}{k+1}.$$
By \eqref{exlpmean2}, for each $k\in\N$, we have 
    $$\frac{1}{M_k} \sum_{n=1}^{M_k} \mu_n(f^{-n}([0,1]))^\frac{1}{p}=\frac{\overset{k+1}{\underset{\ell=1}{\sum}}\left( \overset{a_\ell}{\underset{j=1}{\sum}}2^{-j-\overset{\ell-1}{\underset{i=1}{\sum}}a_i+\overset{\ell-1}{\underset{i=1}{\sum}}b_i}+\overset{b_\ell}{\underset{j=1}{\sum}}2^{j-\overset{\ell}{\underset{i=1}{\sum}}a_i+\overset{\ell-1}{\underset{i=1}{\sum}}b_i} \right)}{\overset{k+1}{\underset{\ell=1}{\sum}}(a_{\ell}+b_{\ell})}>k+1.$$
    Hence, taking $I=\{1\}$ and $B_1=[0,1]$, we see that conditions \eqref{MLY-eq1b} and \eqref{MLY-eq2b} are satisfied. Therefore, by Lemma \ref{lemnilml1}, $T_w$ is mean Li-Yorke chaotic.
\end{example}

 \section*{Acknowledgments}
The author was financed in part by the Fundação Carlos Chagas Filho de Amparo à Pesquisa do Estado do Rio de Janeiro (FAPERJ) – Brazil - ‘Nota 10’ Doctoral Fellowship.
\section*{Declaration of generative AI and AI-assisted technologies in the manuscript preparation process}

During the preparation of this work, the author used ChatGPT (OpenAI) in the following ways.
\begin{itemize}
    \item During the revision of the first version of the manuscript, ChatGPT pointed out that certain hypotheses in Theorems~\ref{teosufc0} and~\ref{sufcb} were unnecessary and suggested modifications to the proofs of the implications $(\Rightarrow)$ in both theorems. The author adopted these suggestions.

    \item The idea of introducing the operator $J_A$ in Step~1 of the proof of the implication $(\Leftarrow)$ in Theorem~\ref{TeoLpcond} arose from a discussion with ChatGPT. However, the precise form of this operator was devised by the author.

    \item ChatGPT was also used to assist with the final review of the language and mathematical content of the manuscript.
\end{itemize}

The author has reviewed the entire manuscript, including all mathematical arguments, and takes full responsibility for its content.


	\smallskip
	
	{\footnotesize

\bigskip\noindent
{\sc Jo\~ao V. A. Pinto}

\smallskip\noindent
Departamento de Matem\'atica Aplicada, Instituto de Matem\'atica, Universidade Federal do Rio de Janeiro, 
Caixa Postal 68530, RJ 21941-909, Brazil.\\
\textit{ e-mail address}: pinto.j.v.a@gmail.com

}


\begin{thebibliography}{99}

\bibitem{ABM}
F.~F.~Alves, N.~C.~Bernardes Jr. and A.~Messaoudi,
\textit{Chain recurrence and average shadowing in dynamics},
Monatsh. Math. \textbf{196} (2021), no.~4, 665--697.

\bibitem{AJK}
V.~Asensio, E.~Jord\'a and T.~Kalmes,
\textit{Power boundedness and related properties for weighted composition operators on $\mathcal{S}(\R^d)$},
J. Funct. Anal. \textbf{288} (2025), no.~3, Paper No.~110745, 33~pp.

\bibitem{BBMP}
N.~C.~Bernardes Jr., A.~Bonilla, V.~M\"uller and A.~Peris,
\textit{Distributional chaos for linear operators},
J. Funct. Anal. \textbf{265} (2013), no.~9, 2143--2163.

\bibitem{BBP}
N.~C.~Bernardes Jr., A.~Bonilla and A.~Peris,
\textit{Mean Li--Yorke chaos in Banach spaces},
J. Funct. Anal. \textbf{278} (2020), no.~3, Paper No.~108343, 31~pp.

\bibitem{BBPW}
N.~C.~Bernardes Jr., A.~Bonilla, A.~Peris and X.~Wu,
\textit{Distributional chaos for operators on Banach spaces},
J. Math. Anal. Appl. \textbf{459} (2018), no.~2, 797--821.

\bibitem{BerBonPin26}
N.~C.~Bernardes Jr., A.~Bonilla and J.~V.~A.~Pinto,
\textit{On the dynamics of weighted composition operators},
J. Math. Anal. Appl. \textbf{555} (2026), no.~2, Paper No.~130171, 45~pp.

\bibitem{Nilson12}
N.~C.~Bernardes Jr., A.~Bonilla and J.~V.~A.~Pinto,
\textit{On the dynamics of weighted composition operators II},
Mediterr. J. Math. \textbf{23} (2026), no.~5, Paper No.~146, 26~pp.

\bibitem{BCDMP2018}
N.~C.~Bernardes Jr., P.~R.~Cirilo, U.~B.~Darji, A.~Messaoudi and E.~R.~Pujals,
\textit{Expansivity and shadowing in linear dynamics},
J. Math. Anal. Appl. \textbf{461} (2018), no.~1, 796--816.

\bibitem{BerMe}
N.~C.~Bernardes Jr. and A.~Messaoudi,
\textit{Shadowing and structural stability for operators},
Ergodic Theory Dynam. Systems \textbf{41} (2021), no.~4, 961--980.

\bibitem{BerPer}
N.~C.~Bernardes Jr. and A.~Peris,
\textit{On shadowing and chain recurrence in linear dynamics},
Adv. Math. \textbf{441} (2024), Paper No.~109539, 46~pp.

\bibitem{Nilson2}
N.~C.~Bernardes Jr. and F.~M.~Vasconcellos,
\textit{Li--Yorke chaotic weighted composition operators},
Rev. Real Acad. Cienc. Exactas F\'is. Nat. Ser. A Mat. RACSAM \textbf{119} (2025), no.~1, Paper No.~13, 22~pp.

\bibitem{Chen}
K.-Y.~Chen,
\textit{Distributional chaos for weighted translation operators on groups},
J. Math. Anal. Appl. \textbf{538} (2024), no.~1, Paper No.~128392, 18~pp.

\bibitem{CirGolPuj}
P.~R.~Cirilo, B.~Gollobit and E.~R.~Pujals,
\textit{Dynamics of generalized hyperbolic linear operators},
Adv. Math. \textbf{387} (2021), Paper No.~107830, 37~pp.

\bibitem{Conley1988}
C.~Conley,
\textit{The gradient structure of a flow: I},
Ergodic Theory Dynam. Systems \textbf{8} (1988), Charles Conley Memorial Issue, 11--26.

\bibitem{DAnDarMai21}
E.~D'Aniello, U.~B.~Darji and M.~Maiuriello,
\textit{Generalized hyperbolicity and shadowing in $L^p$ spaces},
J. Differential Equations \textbf{298} (2021), 68--94.

\bibitem{DarPi}
U.~B.~Darji and B.~Pires,
\textit{Chaos and frequent hypercyclicity for composition operators},
Proc. Edinb. Math. Soc. (2) \textbf{64} (2021), no.~3, 513--531.

\bibitem{Chi}
Z.~Jiang and J.~Li,
\textit{Chaos for endomorphisms of completely metrizable groups and linear operators on Fr\'echet spaces},
J. Math. Anal. Appl. \textbf{543} (2025), no.~2, Paper No.~129033, 51~pp.

\bibitem{KalSan22}
T.~Kalmes and D.~Santacreu,
\textit{Mean ergodic composition operators on spaces of smooth functions and distributions},
Proc. Amer. Math. Soc. \textbf{150} (2022), no.~6, 2603--2616.

\bibitem{LopPap}
A.~L\'opez-Mart\'inez and D.~Papathanasiou,
\textit{Shifts on trees versus classical shifts in chain recurrence},
J. Differential Equations \textbf{433} (2025), Paper No.~113230, 25~pp.

\bibitem{Palis1968}
J.~Palis,
\textit{On the local structure of hyperbolic points in Banach spaces},
An. Acad. Brasil. Ci. \textbf{40} (1968), no.~3, 263--266.

\bibitem{Pinto}
J.~V.~A.~Pinto,
\textit{Distributional and mean Li--Yorke chaos for weighted shifts on Fr\'echet sequence spaces},
J. Math. Anal. Appl. \textbf{564} (2026), no.~2, Paper No.~130895, 22~pp.

\bibitem{Pinto2}
J.~V.~A.~Pinto,
\textit{Shadowing for weighted composition operators on spaces of continuous functions},
arXiv:2607.28361 (2026).

\end{thebibliography}
\end{document}